\documentclass[runningheads]{llncs}
\usepackage[T1]{fontenc}
\usepackage[utf8]{inputenc}
\usepackage{amssymb}
\usepackage{mathtools}
\usepackage{enumitem}
\usepackage{nicefrac}
\usepackage{xcolor}
\usepackage{bm}
\usepackage{hyperref}

\title{The more G\"odels, the better\thanks{This preprint has not undergone peer review (when applicable) or any post-submission improvements or corrections. The Version of Record of this contribution is published in ``Timeless Machines: Computability Across Eras'', and is available online at \url{https://doi.org/10.1007/978-3-032-31348-5_36}}}
\author{Patrick Uftring\orcidID{0000-0003-1053-2951}}

\institute{University of the Bundeswehr Munich, Department of Computer Science, Werner-Heisenberg-Weg 39, 85579 Neubiberg, Germany\\
\email{patrick.uftring@unibw.de}}

\begin{document}	
	\maketitle
	
	\newcommand{\goedel}{\textsf{G}}
	\newcommand{\help}{\textsf{H}}
	\newcommand{\id}{\textsf{id}}
	\newcommand{\dom}{\textsf{dom}}
	\newcommand{\rng}{\textsf{rng}}
	\newcommand{\n}{\mathbb{N}}
	\newcommand{\nn}{\n^\n}
	\newcommand{\weih}{\textsf{W}}
	\newcommand{\weihleq}{\leq_\weih}
	\newcommand{\weiheq}{\equiv_\weih}
	\newcommand{\weiheqc}{\equiv^*_\weih}
	\newcommand{\weihless}{<_\weih}
	\newcommand{\period}{\text{.}}
	\newcommand{\comma}{\text{,}}
	\newcommand{\Circ}{\mathrel{\circ}}
	\newcommand{\restr}[2]{{#1 \mathbin{\upharpoonright} #2}}
	\newcommand{\red}[1]{\textcolor{red}{#1}}
	\newcommand{\pre}{\textsf{pre}}
	\newcommand{\cn}{\textsf{C}_\n}
	
	\begin{abstract}
		Let~${\goedel}$ denote the \emph{G\"{o}del problem}, which maps computable sequences to their codes. We answer the following question by Vasco Brattka: ``Does~${\goedel}$ have the same Weihrauch degree as the compositional product~${\goedel * \goedel}$?'' We show that this is false:~${\goedel}$ is strictly weaker than~${\goedel * \goedel}$. In fact, we even derive the more general strict reduction~${\goedel^{[n]} \weihless \goedel^{[n+1]}}$ for all~${n \in \n}$ by showing that~${\goedel}$ satisfies a right-cancellative property.
	\end{abstract}
	

	\section{Introduction}
	
	Weihrauch reducibility compares partial multi-valued functions~${f, g: \subseteq \nn \rightrightarrows \nn}$, which we call \emph{problems}.\footnote{Problems can also be defined on more general \emph{represented spaces} (cf.~\cite[Section~11.2]{BGP}).}
	Elements~${x}$ in~${\dom(f) := \{x \in \nn \mid f(x) \neq \emptyset\}}$, the domain of~${f}$, are called \emph{instances} and elements in~${f(x)}$ are their \emph{solutions}.	
	We write~${f \weihleq g}$ (and say that~${f}$ \mbox{(Weihrauch-)\emph{reduces}} to~${g}$) if computable transformations and a single application of~${g}$ are enough to solve any instance of~${f}$. We write~${f \weiheq g}$ if additionally~${g \weihleq f}$ holds. The ensuing partial order of \emph{Weihrauch degrees} enjoys a rich structure that has been studied intensely in the last years (see~\cite{BGP} for a comprehensive survey).
	
	Using the compositional product (cf.~\cite[Section~4]{BGM12} and~\cite[Corollary~3.7]{BP18}), we can express applications of multiple problems, one after another. For arbitrary~${f, g, h: \subseteq \nn \rightrightarrows \nn}$, the reduction~${f \weihleq g * h}$ means that any instance of~${f}$ can be solved by computable transformations together with a single application of~${h}$ followed by a single application of~${g}$.
	For a given problem~${f}$, we can ask if~${f \weihless f * f}$ holds, i.e.~if multiple applications of~${f}$ lead to a properly stronger problem. This is true for some problems (e.g.~\textsf{LPO}, see \cite[Proposition~3.11]{BP18}) but false for others (e.g.~$\cn$, see \cite[Theorem~3.12]{BP18}). In the latter case, we derive~${f \weiheq f * f}$.
	
	In this article, we consider the following Weihrauch problem:
	\begin{definition}
		The \emph{G\"{o}del problem}~${\goedel:\subseteq \nn \rightrightarrows \n}$ is a partial multi-valued function defined on all computable sequences. We set
		\begin{equation*}
			\goedel(x) := \{e \in \n \mid{} x_n = \varphi_e(n) \text{ for all } n \in \n\}
		\end{equation*}
		for any such sequence~${x \in \dom(\goedel)}$.
	\end{definition}
	Hence,~${\goedel(x)}$ maps any computable sequence~${x \in \nn}$ to its codes. Intuitively, the G\"{o}del problem translates from the type-2 world back to the type-1 world and acts as (the weakest) right inverse to~${\varphi}$.
	
	This problem has been introduced and studied by Vasco Brattka in \cite{BrattkaGoedel}. He could show that with respect to the continuous Weihrauch degrees (where instead of only computable transformations, we allow \emph{continuous} ones), the G\"{o}del problem is equivalent to the choice principle~${\cn}$. From this property, it inherits the equivalence~${\goedel \weiheqc \goedel * \goedel}$: With respect to the \emph{continuous} Weihrauch degrees, a single application of~${\goedel}$ is as good as two (or any larger finite amount).
	
	However, the employed arguments rely on \emph{non-computable} transformations. With respect to (regular) Weihrauch reducibility, he asked if the same result could be shown and formulated the following question (cf.~\cite[Problem~26]{BrattkaGoedel}):
	\begin{problem}
		Is~${\goedel \weiheq \goedel * \goedel}$?
	\end{problem}
	In \cite[Theorem~25]{BrattkaGoedel}, he showed that this can be true, interestingly enough, if the right hand side is restricted to only computable instances. In Theorem~\ref{thm:1}, however, we will see that the equivalence is \emph{wrong} without such a restriction.
	
	In fact, Theorem~\ref{thm:3} shows the following surprising right-cancellative property: For any two problems~${f, g: \subseteq \nn \rightrightarrows \nn}$ with
	\begin{align*}
		f * \goedel &\weihleq g * \goedel\comma
	\shortintertext{we already derive}
		f &\weihleq g
	\end{align*}
	if the domain of~${f}$ is \emph{overt} (see e.g.~\cite{PaulyOvert} and Definition~\ref{def:overt}). In Theorem~\ref{thm:2}, this allows us to show our main result~${\goedel^{[n]} \weihless \goedel^{[n+1]}}$ inductively, i.e.~that~${n}$-many applications of~${\goedel}$ are still strictly weaker than~${(n+1)}$-many ones, for any~${n \in \n}$.
	
	Although it is not important for our results, we tried but were not able to lift the overtness-requirement on the domain of~${f}$. We invite the reader to solve this open problem, which we formulate as Question~\ref{quest} in the last section.
	
	In Section~\ref{sec:prelims}, we fix our notation and introduce all required definitions and results on Weihrauch reducibility with focus on those concerning the compositional product. In Section~\ref{sec:simple}, we show that~${\goedel \weihless \goedel * \goedel}$ holds. In Section~\ref{sec:hard}, we extend on these ideas to show the mentioned right-cancellative property of~${\goedel}$ and close with our main result~${\goedel^{[n]} \weihless \goedel^{[n+1]}}$ for all~${n \in \n}$.
	
	\section{Preliminaries and Notation}\label{sec:prelims}
	
	We call partial multi-valued functions~${f:\subseteq \nn \rightrightarrows \nn}$ \emph{problems}.
	We write~${\dom(f)}$ for the set of all~${x \in \nn}$ with~${f(x)}$ non-empty.
	If we write~${\n}$ as domain or codomain of a problem, we mean~${\nn}$ but restricted to constant sequences.
	Given~${n \in \n}$, we write~${\bm{n}}$ for the constant sequence that only consists of members equal to~${n}$.
	One of the simplest problems is given by~${\id: \nn \to \nn}$ with~${\id(x) := x}$ for all~${x \in \nn}$.
	
	For any~${X}$, the set of all finite sequences with members in~${X}$ is denoted by~${X^*}$. We write~${\sigma * \tau}$ and~${\sigma * x}$ for the concatenation of~${\sigma \in X^*}$ with finite~${\tau \in X^*}$ and even infinite~${x \in X^\n}$.
	
%
	
	We write~${\langle \cdot, \cdot \rangle: \n \times \n \to \n}$ for Cantor's pairing function. We overload this notation and use computable (see below) functions~${\langle \cdot, \cdot \rangle: \nn \times \nn \to \nn}$ as well as~${\pi^l, \pi^r: \nn \to \nn}$ with~${\langle \pi^l(x), \pi^r(x) \rangle = x}$,~${\pi^l(\langle x, y \rangle) = x}$, and~${\pi^r(\langle x, y \rangle) = y}$, for all~${x, y \in \nn}$.\footnote{Usually,~${\langle x, y \rangle}$ is implemented by mapping~${x}$ to all even and~${y}$ to all odd indices.} We overload this notation for a third time (cf.~\cite[p.~347]{BGP}): Given problems~${f, g:\subseteq \nn \rightrightarrows \nn}$, we write
	$\langle f, g \rangle: \subseteq \nn \rightrightarrows \nn$ for the problem with~${\dom(\langle f, g \rangle) := \dom(f) \cap \dom(g)}$ and~${\langle f, g \rangle(x) := \langle f(x), g(x) \rangle}$ for all common~${x \in \dom(\langle f, g \rangle)}$.
	
	Also (cf.~\cite[Definition~11.1.2]{BGP}), we set~${(f \times g):\subseteq \nn \rightrightarrows \nn}$ to be the problem with~${\dom(f \times g) := \dom(f) \times \dom(g)}$ and~${(f \times g)(\langle x, y \rangle) := \langle f(x), g(y) \rangle}$ for all~${x \in \dom(f)}$ and~${y \in \dom(g)}$. Finally, we write~${(f \circ g):\subseteq \nn \rightrightarrows \nn}$ for the problem where~${\dom(f \circ g)}$ consists of all~${x \in \dom(g)}$ with~${g(x) \subseteq \dom(f)}$ and it is defined by~${(f \circ g)(x) := \{z \in f(y) \mid y \in g(x)\}}$ for all~${x \in \dom(f \circ g)}$.\footnote{It should be noted that this last definition distinguishes the category of partial multi-valued functions from the category of relations.}
	
	As usual, we code infinite families of sequences into one. In order to extract them, we define~${\pi_n: \nn \to \nn}$ with~${\pi_n(x)_i := x_{\langle n, i \rangle}}$ for all~${n, i \in \n}$ and~${x \in \nn}$. In order to make the index dependent on our input, we also define~${\pi:\subseteq \nn \to \nn}$ with~${\pi(\langle \bm{n}, x \rangle) := \pi_n(x)}$ for all~${n \in \n}$ and~${x \in \nn}$. Finally, we write~${\zeta: \subseteq \nn \to \nn}$ for the function that is defined on all~${x \in \nn}$ with infinitely many positive values and set both~${\zeta(\langle 0 \rangle * x) := \zeta(x)}$ as well as~${\zeta(\langle n+1 \rangle * x) := \langle n \rangle * \zeta(x)}$ for all~${n \in \n}$ and~${x \in \dom(\zeta)}$. Intuitively,~${\zeta}$ removes all members equal to zero and decrements everything that remains by~${1}$.
	
	The functions~${\pi_n}$ for~${n \in \n}$ as well as~${\zeta}$ will also be applied to finite sequences: Given~${\sigma \in \n^*}$, the sequence~${\pi_n(\sigma)}$ has maximal length such that~${\langle n, i \rangle < \sigma}$ holds for all~${i < |\pi_n(\sigma)|}$. It is defined like above, i.e.~we have~${\pi_n(\sigma)_i := \sigma_{\langle n, i \rangle}}$ for any such~${i}$. Similarly, the length of~${\zeta(\sigma)}$ is given by the amount of positive members in~${\sigma}$. Apart from the additional case~${\zeta(\langle \rangle) := \langle \rangle}$, it is recursively defined as above.
	
	With~${\varphi^x_e:\subseteq \n \to \n}$, we denote the partial function computed by the machine with code~${e \in \n}$ and oracle~${x \in \nn}$. If no oracle is used, we simply write~${\varphi_e}$ without superscript. Given~${\sigma \in \n^*}$, we write~${\varphi^\sigma_e}$ for the longest finite sequence of length below~${|\sigma|}$ that emerges from the machine with code~${e}$ after at most~${|\sigma|}$-many time steps that only access information from our oracle(-prefix)~${\sigma}$ on indices below~${|\sigma|}$. The sequence~${\varphi^\sigma_e}$ is a prefix of~${\varphi^\tau_e}$ whenever~${\sigma}$ is one of~${\tau}$, for~${\sigma, \tau \in \n^*}$.	
	Moreover, if~${\varphi^x_e}$ is total for~${x \in \nn}$ and~${e \in \n}$, then~${(\varphi^{\restr{x}{n}}_e)_{n \in \n} \subseteq \n^*}$ converges (without mind changes) to~${\varphi^x_e}$ if we interpret the latter as infinite sequence. We call~${f:\subseteq \n \to \n}$ \emph{computable} if there is~${e \in \n}$ with~${f \subseteq \varphi_e}$. We call~${g:\subseteq \nn \colon\to \nn}$ \emph{computable} if there is~${e \in \n}$ with~${g(x)_n = \varphi^x_e(n)}$ for all elements~${x \in \dom(g)}$ and~${n \in \n}$.
	
	Given two problems~${f, g:\subseteq \nn \rightrightarrows \nn}$, we say that~${f}$ \emph{Weihrauch reduces} to~${g}$ (write~${f \weihleq g}$) if and only if there are computable~${h:\subseteq \nn \to \nn}$ (for instances) and~${k:\subseteq \nn \to \nn}$ (for solutions) such that any arbitrary instance~${x \in \dom(f)}$ yields an instance~${k(x) \in \dom(g)}$, and any solution~${y \in (g \circ k)(x)}$ yields a solution~${h(\langle x, y \rangle) \in f(x)}$.
	
	If, additionally,~${g \weihleq f}$ holds, we write~${f \weiheq g}$. Otherwise, we write~${f \weihless g}$.
	Finally, we define the compositional product: Given~${f, g:\subseteq \nn \rightrightarrows \nn}$, we define the degree
		\begin{equation*}
			f * g := \max{}_{\leq_\textsf{W}} \{f' \circ g' \mid f' \weihleq f \text{ and } g' \weihleq g\}\period
		\end{equation*}
	This was first defined in \cite[Section~4]{BGM12} and proven to exist for all problems in \cite[Corollary~3.7]{BP18}. It is associative and~${\id}$ is its neutral element (cf.~\cite[Proposition~4.2 and~Observation~4.3]{BP18}). Given a problem~${f:\subseteq \nn \rightrightarrows \nn}$, we define~${f^{[0]} := \id}$ and~${f^{[n+1]} := f^{[n]} * f}$ for all~${n \in \n}$.
	
	\section{Two G\"{o}dels}\label{sec:simple}
	
	In this section, we begin with the following result:
	\begin{theorem}\label{thm:1}
		$\goedel \weihless \goedel * \goedel$
	\end{theorem}
	Although it will be subsumed by Theorem~\ref{thm:2} in the next section, we still present the argument for this special case as it is significantly more elegant and introduces us to the more complicated ideas required by the following section in a simplified setting.
	
	Since compositional products are somewhat cumbersome to work with, our first step is to substitute the right hand side with a more concrete problem:
	\begin{definition}
		The \emph{helper problem}~${\help:\subseteq \nn \rightrightarrows \n}$ is a partial multi-valued function with domain
		\begin{align*}
			\dom(\help) &:= \{x \in 2^\n \mid \text{$\pi_n(x)$ is computable for each~${n \in \n}$}\}\period
			\shortintertext{We set}
			\help(x) &:= \{e_1 \in \n \mid \text{$e_1$ is code of~${\pi_{e_0}(x)}$ where~${e_0}$ is code of~${\pi_0(x)}$}\}
		\end{align*}
		for any~${x \in \dom(\help)}$.
	\end{definition}
	With the next result, we see that Theorem~\ref{thm:1} already follows from the more concrete statement~${\goedel \weihless \help}$:
	\begin{lemma}\label{lem:H_leq_G*G}
		$\help \weihleq \goedel * \goedel$
	\end{lemma}
	\begin{proof}
		Let~${x \in \dom(\help)}$ be arbitrary. First, we are interested in~${e_0 \in (\goedel \circ \pi_0)(x)}$. Then, we use~${e_0}$ as an index and consider the sequence~${\pi_{e_0}(x) = \pi(\langle \bm{e_0}, x \rangle)}$. The second application of the G\"{o}del problem yields our solution~${e_1 \in (\goedel \Circ \pi)(\langle \bm{e_0}, x \rangle)}$. Combining everything, we arrive at the reduction
		\begin{equation*}
			\help \weihleq \goedel \circ \pi \circ \langle \goedel \circ \pi_0, \id \rangle \weihleq \goedel * \goedel\period
		\end{equation*}
		In the second inequality, we used that
		\begin{equation*}
			\langle \goedel \circ \pi_0, \id \rangle \weihleq (\goedel \times \id) \circ \langle \pi_0, \id \rangle
		\end{equation*}
		holds combined with the fact that the computable functions~${\pi}$ and~${\langle \pi_0, \id \rangle}$ reduce to~${\id}$, which is neutral with respect to the compositional product. Moreover, we employed the property that any problem~${f:\subseteq \nn \rightrightarrows \nn}$ is equivalent to its cylindrification~${f \times \id}$ (cf.~\cite[Definition~3.4 and Proposition~3.7]{BG11}).
	\end{proof}
	Now that our task has been simplified, we prepare our main proof method. We begin with the notion of \emph{nice} sequences, which will approximate elements in~${\dom(\help)}$.
	\begin{definition}
		Let~${\#: \n^* \cup \nn \to \n}$ be the function that counts the amount of positive members in a (finite or infinite) sequence.
		A finite sequence~${\sigma \in 2^*}$ is \emph{nice} if and only if~${(\# \circ \pi_n)(\sigma) \leq 1}$ holds for any~${n > 0}$.
	\end{definition}
	The heart of our proof lies in the following definition, which is based on an idea that goes as far back as Spector (cf.~\cite{Spector}). Depending on whether the instance-generating part of our claimed reduction~${\help \weihleq \goedel}$ satisfies the following condition, we show that it is either (somewhat) constant or produces non-computable results. Each case will lead to a contradiction in Lemmas~\ref{lem:e_splitting_no} and~\ref{lem:e_splitting_yes}. 
	\begin{definition}
		A code~${e \in \n}$ satisfies the \emph{splitting property} if and only if for any nice~${\sigma \in 2^*}$, there are~${\tau_0, \tau_1 \in 2^*}$ satisfying the following:
		\begin{itemize}
			\item~${\tau_0}$ and~${\tau_1}$ are nice extensions of~${\sigma}$,
			\item~${\pi_0(\tau_0) = \pi_0(\tau_1)}$, and
			\item~${\varphi_e^{\tau_0}}$ and~${\varphi_e^{\tau_1}}$ are incomparable (i.e.~both sequences differ at a common index)
		\end{itemize}
	\end{definition}
	For the purpose of the following two lemmas, let us fix two computable functions~${h:\subseteq \nn \to \nn}$ and~${k:\subseteq \nn \to \nn}$. Moreover, let~${e \in \n}$ be a code for $k$. We investigate the following statement:
	\begin{equation}\tag{$*$}
		\help \weihleq \goedel \quad \text{is realized by~${h}$ (for solutions) and~${k}$ (for instances)}
	\end{equation}
	\begin{lemma}\label{lem:e_splitting_no}
		If~${e}$ violates the splitting property, then ($*$) cannot be satisfied.
	\end{lemma}
	\begin{proof}
		If the splitting property does not hold for~${e}$, then there must be some nice~${\sigma \in 2^*}$ such that~${\varphi_e^{\tau_0}}$ and~${\varphi_e^{\tau_1}}$ are comparable for any two nice extensions~${\tau_0, \tau_1 \in 2^*}$ of~${\sigma}$ with~${\pi_0(\tau_0) = \pi_0(\tau_1)}$.
		
		Let~${(x_n)_{n < |\sigma|} \subseteq 2^\n}$ be a collection of~${|\sigma|}$-many computable sequences with the following two properties: First,~${x_0}$ is an infinite extension of~${\pi_0(\sigma)}$ such that the smallest code for~${x_0}$ lies above~${|\sigma|}$. (This can be achieved by applying the pigeonhole principle to the set of all computable extensions of~${\sigma}$.) Secondly,~${x_n}$ is simply the result of extending~${\pi_n(\sigma)}$ with infinitely many zeros, i.e.~we set~${x_n := \pi_n(\sigma) * \bm{0}}$, for all remaining~${n}$ with~${0 < n < |\sigma|}$.
		
		Then, we define~${f:\subseteq 2^\n \to \dom(\help)}$ that maps any~${z \in 2^\n}$  with~${\#(z) \leq 1}$ to the unique~${f(z)}$ satisfying~${(\pi_n \circ f)(z) = x_n}$ for all~${n < |\sigma|}$ and~${(\pi_n \circ f)(z) = z}$ for all~${n \geq |\sigma|}$. Since both~${z}$ and each~${x_n}$ for~${n < |\sigma|}$ are computable, it is guaranteed that~${f(z)}$ lies in the domain of~${\help}$. As any code of~${(\pi_0 \circ f)(z)}$ lies above~${|\sigma|}$ and~${(\pi_n \circ f)(z) = z}$ holds for all such~${n \geq |\sigma|}$, we have~${(\help \circ f)(z) = \goedel(z)}$, for all~${z \in \dom(f)}$.
		
		Assume that ($*$) holds. We claim that this makes~${\help \circ f}$ continuous (and even computable). First, we note that~${k}$ is constant on the range of~${f}$: Let~${z \in \dom(f)}$ be arbitrary. Then,~${f(z)}$ is an extension of~${\sigma}$: By definition,~${x_n = (\pi_n \circ f)(z)}$ extends~${\pi_n(\sigma)}$ for each~${n < |\sigma|}$. Moreover,~${\pi_n(\sigma)}$ is empty for~${n \geq |\sigma|}$, which makes~${(\pi_n \circ f)(z)}$ a trivial extension. Hence, we conclude that~${f(z)}$ is an extension of~${\sigma}$. Next, we claim that any initial segment of~${f(z)}$ is nice. Let~${n > 0}$ be arbitrary. If~${n < |\sigma|}$ holds, then~${(\pi_n \circ f)(z)}$ extends~${\pi_n(\sigma)}$ with zeros. Since~${\sigma}$ is nice, the latter contains at most a single~${1}$, which transfers to the former. If~${n \geq |\sigma|}$ holds, then~${(\pi_n \circ f)(z) = z}$ holds, which contains at most a single~${1}$ by assumption on~${z}$. We conclude~${(\# \circ \pi_n \circ f)(z) \leq 1}$ for all~${n > 0}$ and, hence, the property~${(\# \circ \pi_n)(\tau) \leq 1}$ for all initial segments~${\tau}$ of~${f(z)}$, and~${n > 0}$. This makes any such segment nice by definition.
		
		Consider two sequences~${z, w \in \dom(f)}$. By the previous paragraph, we know that any two initial segments~${\tau_0}$ and~${\tau_1}$ of~${f(z)}$ and~${f(w)}$, respectively, are nice. If~${|\tau_0|, |\tau_1| \geq |\sigma|}$ holds, then they are also extensions of~${\sigma}$. Additionally, if~${\tau_0}$ and~${\tau_1}$ have the same length, then~${\pi_0(\tau_0) = \pi_0(\tau_1)}$ holds as both are initial segments of~${x_0}$ with the same length. We conclude that~${\varphi_e^{\tau_0}}$ and~${\varphi_e^{\tau_1}}$ are comparable. With~${f(z), f(w) \in \rng(f) \subseteq \dom(\help)}$, we know that~${k}$ is defined on both~${f(z)}$ and~${f(w)}$. Moreover, since~${e}$ computes~${k}$, both yield the same value. In conclusion,~${k \circ f}$ is constant. Let~${i \in \n}$ be such that~${\varphi_i = (k \circ f)(z)}$ holds for all~${z \in \dom(f)}$.
		Hence, from~${i \in (\goedel \circ k \circ f)(z)}$, we derive
		\begin{align*}
			h(\langle f(z), \bm{i} \rangle) \in (h \circ \langle \id, \goedel \circ k \rangle \circ f)(z) \subseteq (\help \circ f)(z) = \goedel(z)
		\end{align*}
		for all~${z \in \dom(f)}$. In particular,~${z \mapsto h(\langle f(z), \bm{i} \rangle)}$ witnesses the continuity (even computability) of~${\goedel}$ on~${\dom(f)}$. But this leads to a contradiction:~${h(\langle f(\bm{0}), \bm{i} \rangle)}$ computes a code for the constant zero sequence~${\bm{0}}$. By continuity, there is~${z \in 2^*}$ with~${\#(z) = 1}$ and~${h(\langle f(\bm{0}), \bm{i} \rangle) = h(\langle f(z), \bm{i} \rangle)}$. However, since~${\bm{0}}$ and~${z}$ are distinct, they clearly do not share codes.
	\end{proof}
	\begin{lemma}\label{lem:e_splitting_yes}
		If~${e}$ satisfies the splitting property, then ($*$) cannot hold.
	\end{lemma}
	\begin{proof}
		If~${e}$ satisfies the splitting property, we construct a map~${T\colon 2^* \to 2^*}$ by defining approximations~${T_n:\subseteq 2^* \to 2^*}$ in stages. At each stage~${n \in \n}$, the current construction~${T_n}$ is supposed to satisfy the following invariants:~${T_n(\tau)}$ properly extends~${T_n(\sigma)}$ if~${\tau}$ properly extends~${\sigma}$, for~${\sigma, \tau \in \dom(T_n)}$. The range of~${T_n}$ only consists of nice sequences. The range of~${\pi_0 \circ T_n}$ only consists of pairwise comparable sequences. The domain of~${T_n}$ is finite and whenever it is defined on one of~${\sigma * \langle 0 \rangle}$ or~${\sigma * \langle 1 \rangle}$, then it must already be defined on both. Moreover,~${\varphi^{T_n(\sigma * \langle 0 \rangle)}_e}$ and~${\varphi^{T_n(\sigma * \langle 1 \rangle)}_e}$ must be incomparable, for any such~${\sigma \in \dom(T_n)}$.
		
		We begin with~${T_0}$. This function is only defined on the empty sequence~${\langle \rangle}$, which it maps to itself. Now, assume that~${T_n}$ has already been defined. Consider the smallest sequence (i.e.~of smallest code)~${\sigma \in \dom(T_n)}$ such that neither~${\sigma * \langle 0 \rangle}$ nor~${\sigma * \langle 1 \rangle}$ lies in the domain of~${T_n}$. By our invariant, we know that~${T_n(\sigma)}$ is nice. Let~${\rho}$ be a nice extension of~${T_n(\sigma)}$ such that~${\pi_0(\rho)}$ extends any sequence in the range of~${\pi_0 \circ T_n}$: For this, we use the assumption that~${\pi_0 \circ T_n}$ only produces sequences that are pairwise comparable. Then,~${\rho}$ can be chosen such that~${\pi_0(\rho)}$ is the longest of these sequences while~${\pi_n(\rho)}$ simply extends~${(\pi_n \circ T_n)(\sigma)}$ with zeros, for~${n > 0}$. The latter ensures that~${\rho}$ stays nice. Now, let~${\tau_0, \tau_1 \in 2^*}$ be nice extensions of~${\rho}$ with~${\pi_0(\tau_0) = \pi_0(\tau_1)}$ such that~${\varphi^{\tau_0}_e}$ and~${\varphi^{\tau_1}_e}$ are incomparable. Then, we set~${T_{n+1} := T_n \cup \{(\sigma * \langle 0 \rangle, \tau_0), (\sigma * \langle 1 \rangle, \tau_1)\}}$. It is easy to see that~${T_{n+1}}$ still satisfies our invariants.
		
		After the sequence~${(T_n)_{n \in \n}}$ has been defined, we set~${T := \bigcup_{n \in \n} T_n}$. This function now still satisfies all of our invariants except for the finite domain. In fact, since in each step the domain of~${T_n}$ is extended in a fair manner,~${T}$ is total on~${2^*}$. Finally,~${T}$ allows us to define the continuous function~${\bar{T}\colon 2^\n \to 2^\n}$ with~${\bar{T}(x) := \lim_{n \in \n} T(\restr{x}{n})}$ for all~${x \in 2^\n}$. (It should be noted that this limit does not involve mind changes:~${\bar{T}(x)}$ extends~${T(\restr{x}{n})}$ for any~${x \in 2^\n}$ and~${n \in \n}$.)
		
		We claim that~${\rng(\bar{T}) \subseteq \dom(\help)}$ holds and that~${k \circ \bar{T}}$ is injective. Let us begin with the former. First, we return to the construction of~${(T_n)_{n \in \n}}$ and notice that it is effective: All constructions were explicit and the search for extensions~${\tau_0}$ and~${\tau_1}$ of~${\rho}$ is unproblematic since all involved properties are decidable. Hence,~${T}$ and~${\bar{T}}$ are computable functions. Therefore, also~${(\pi_0 \circ \bar{T})(\bm{0})}$ is computable. Since~${(\pi_0 \circ T)(\sigma)}$ and~${(\pi_0 \circ T)(\tau)}$ are comparable for any two~${\sigma, \tau \in 2^*}$, we conclude that also~${(\pi_0 \circ \bar{T})(x) = (\pi_0 \circ \bar{T})(\bm{0})}$ is computable for any~${x \in 2^\n}$. Moreover,~${(\# \circ \pi_n \circ \bar{T})(x) \leq 1}$ for~${n > 0}$ follows from the fact that the range of~${T}$ only consists of nice sequences. In particular,~${(\pi_n \circ \bar{T})(x)}$ is trivially computable for any~${n > 0}$. In conclusion, we have~${\bar{T}(x) \in \dom(\help)}$ for any~${x \in 2^\n}$.
		
		Next, we show that~${k \circ \bar{T}}$ is injective. Consider two distinct~${x, y \in 2^\n}$. There is~${\sigma \in 2^*}$ such that, w.l.o.g.,~${\sigma * \langle 0 \rangle}$ and~${\sigma * \langle 1 \rangle}$ are initial segments of~${x}$ and~${y}$, respectively. By definition, we know that~${\varphi^{\tau_0}_e}$ and~${\varphi^{\tau_1}_e}$ for~${\tau_0 := T(\sigma * \langle 0 \rangle)}$ as well as~${\tau_1 := T(\sigma * \langle 1 \rangle)}$ are incomparable. Hence,~${(k \circ \bar{T})(x)}$ and~${(k \circ \bar{T})(y)}$ are distinct.
		
		With~${\rng(\bar{T}) \subseteq \dom(\help) \subseteq \dom(k)}$ and the injectiveness of~${k \circ \bar{T}}$, we conclude that~${(k \circ \bar{T})(2^\n) \subseteq \dom(\goedel)}$ must be uncountable. However, the problem~${\goedel}$ only accepts computable sequences, of which there are only countably many.
	\end{proof}
	Finally, we gather all of our results:
	\begin{proof}[Theorem~\ref{thm:1}]
		Any Weihrauch problem~${f:\subseteq \nn \rightrightarrows \nn}$ satisfies~${f \weihleq f * f}$:
		\begin{align*}
			f \weihleq \langle f, f \rangle \weihleq (f \times \id) \circ (\id \times f) \circ \langle \id, \id \rangle \weihleq f * f\period
		\end{align*}
		Hence, we only have to show that~${\goedel * \goedel}$ does not reduce to~${\goedel}$. Assume, for contradiction, that it does. Then, we also have~${\help \weihleq \goedel}$ by Lemma~\ref{lem:H_leq_G*G}. This reduction is realized by computable~${h:\subseteq \nn \to \nn}$ (for solutions) and~${k:\subseteq \nn \to \nn}$ (for instances). Let~${e \in \n}$ be a code of~${k}$. Then by Lemmas~\ref{lem:e_splitting_no} and~\ref{lem:e_splitting_yes}, we see that it does not matter if~${e}$ satisfies the splitting condition or not. In either case,~${h}$ and~${k}$ cannot realize a reduction~${\help \weihleq \goedel}$. We conclude that our assumption from the beginning, i.e.~$\goedel * \goedel \weihleq \goedel$, must have been wrong and we arrive at the strict reduction~${\goedel \weihless \goedel * \goedel}$.
	\end{proof}
	
	\section{More G\"{o}dels}\label{sec:hard}
	
	In this section, we prove the following generalization of Theorem~\ref{thm:1}:
	\begin{theorem}\label{thm:2}
		For any~${n \in \n}$, we have~${\goedel^{[n]} \weihless \goedel^{[n+1]}}$.
	\end{theorem}
	The general proof idea is the same as in the previous section. However, the presence of compositional products on the left hand side increases the complexity significantly. Similar to before, we begin with a helper problem. However, this time, we define~${\help_f}$ for any problem~${f:\subseteq \nn \rightrightarrows \nn}$. In the previous section, we showed~${\help \weihleq \goedel * \goedel}$. Now, we even aim for an equivalence~${\help_f \weiheq f * \goedel}$ (see the next Lemma~\ref{lem:H_f=f*G}).
	\begin{definition}
		Let~${f:\subseteq \nn \rightrightarrows \nn}$ be an arbitrary problem. Then, the helper problem (with respect to~${f}$)~${\help_f:\subseteq \nn \rightrightarrows \nn}$ is a partial multi-valued function with domain
		\begin{align*}
			\dom(\help_f) &:= \{x \in \nn \mid \parbox[t]{20em}{$\pi_0(x)$ is computable and\\$(\zeta \circ \pi_{e+1})(x) \in \dom(f)$ for any code~${e}$ of~${\pi_0(x)\}}$}
			\shortintertext{and we set}
			\help_f(x) &:= \{\langle\bm{e}, y\rangle \in \nn \mid \parbox[t]{18em}{$e$ is a code of~${\pi_0(x)}$ and\\$y$ is a solution of~${(f \circ \zeta \circ \pi_{e+1})(x)\}}$}
		\end{align*}
		for any~${x \in \dom(\help_f)}$.
	\end{definition}
	The problem~${\help}$ from the previous section (roughly) corresponds to~${\help_\goedel}$.	
	The addition of~${\zeta}$ in our new definition allows us to try computing instances of~${f}$ for any possible result of~${\goedel}$ since any such computation might stall or, in the worst case, not produce an infinite sequence at all. This is crucial for deriving the following result:
	\begin{lemma}\label{lem:H_f=f*G}
		For any problem~${f:\subseteq \nn \rightrightarrows \nn}$, we have~${\help_f \weiheq f * \goedel}$.
	\end{lemma}
	\begin{proof}
		Let~${x \in \dom(\help_f)}$ be arbitrary. First, we determine a code~${e \in (\goedel \circ \pi_0)(x)}$. Then, consider~${\pi_{e+1}(x) = \pi(\langle \bm{e} + 1, x \rangle)}$ and find~${y \in (f \circ \zeta \circ \pi)(\langle \bm{e}+1, x \rangle)}$. Finally, we have to output the pair~${\langle \bm{e}, y \rangle}$. Since~${\bm{e}}$ can be expressed as~${\pi^l(\langle \bm{e}, x \rangle)}$, we are just looking for a solution of~${\langle \pi^l, f \circ \zeta \circ \pi \circ (i \times \id) \rangle (\langle \bm{e}, x \rangle)}$. Here,~${i\colon \n \to \n}$ increments~${\bm{e}}$ to~${\bm{e}+1}$, i.e.~we set~${i(n) := n+1}$ for all~${n \in \n}$. Hence, we arrive at the reduction
		\begin{equation*}
			\help_f \weihleq \langle \pi^l, f \circ \zeta \circ \pi \circ (i \times \id) \rangle \circ \langle \goedel \circ \pi_0, \id \rangle \weihleq f * \goedel\period
		\end{equation*}
		For the other direction, consider problems~${f', g':\subseteq \nn \rightrightarrows \nn}$ with~${f' \weihleq f}$ as well as~${g' \weihleq \goedel}$ such that~${f' \circ g' \weiheq f * \goedel}$ holds. From the assumed reductions, we find computable functions~${h_1, h_2, k_1, k_2:\subseteq \nn \to \nn}$ with
		\begin{equation*}
			f * \goedel \weihleq f' \circ g' \weihleq h_1 \circ \langle \id, f \circ k_1 \rangle \circ h_2 \circ \langle \id, \goedel \circ k_2 \rangle\period
		\end{equation*}
		Let~${e \in \n}$ be code of a machine realizing~${k_1 \circ h_2}$. Let~${x \in \nn}$ be an instance of the problem on the right hand side. We describe how to construct an instance~${y \in \dom(\help_f)}$ such that any solution of~${\help_f(y)}$ solves the right hand side with respect to our original instance~${x}$.
		
		First, we set~${\pi_0(y) := k_2(x)}$. Moreover, for each~${n \in \n}$, we study the behavior of the machine of code~${e}$ with respect to the oracle~${\langle x, \bm{n} \rangle}$. The sequence~${\pi_{n+1}(y)}$ is then defined in parallel to the steps that our machine takes: Whenever it produces a value~${k}$, we add~${k+1}$ to our current prefix of~${\pi_{n+1}(y)}$. Whenever it stalls and does not produce anything new, we add~${0}$ instead. Clearly,~${y}$ is computable from~${x}$. By assumption,~${\pi_0(y) = k_2(x)}$ must be computable. Let~${n \in \n}$ be a code of this sequence. Then~${n \in (\goedel \circ k_2)(x)}$ holds and~${k_1 \circ h_2}$ must be defined on~${\langle x, \bm{n} \rangle}$. Hence,~${\varphi_e}$ produces infinitely many values using our oracle resulting in~${(\zeta \circ \pi_{n+1})(y) = (k_1 \circ h_2)(y) \in \dom(f)}$. Thus,~${y}$ lies in the domain of~${\help_f}$. Moreover, any solution~${\langle \bm{n}, z \rangle \in \help_f}$ satisfies~${n \in (\goedel \circ k_2)(x)}$ as well as~${z \in (f \circ k_1 \circ h_2)(\langle x, \bm{n} \rangle)}$ and, therefore, allows us to compute a solution of~${x}$ for our original problem using~${h_1(\langle h_2(\langle x, \bm{n} \rangle), z  \rangle)}$. By transitivity,~${f * \goedel}$ reduces to~${\help_f}$.
	\end{proof}
	
	For a reason, which will become apparent later (during the proof of Lemma~\ref{lem:e_dagger_splitting_yes}), some restrictions on the domains of our problems will be necessary:
	\begin{definition}\label{def:overt}
		We call a subset~${X \subseteq \nn}$ \emph{overt} if and only if the set
		\begin{equation*}
		\pre(X) := \{\sigma \in \n^* \mid \text{$\sigma$ is prefix of some~${x \in X}$}\}
		\end{equation*}
		is computably enumerable.
	\end{definition}
	\begin{lemma}\label{lem:G^n_overt_domain}
		The domain of (some problem within the degree)~${\goedel^{[n]}}$ is overt, for any~${n \in \n}$.
	\end{lemma}
	\begin{proof}
		For~${n = 0}$, the problem~${\id \weiheq \goedel^{[0]}}$ is total and, therefore, trivially overt. For positive~${n \in \n}$, let~${f:\subseteq \nn \rightrightarrows \nn}$ be a problem with~${f \weiheq \goedel^{[n-1]}}$. Hence, we have~${\help_f \weiheq f * \goedel \weiheq \goedel^{[n]}}$ by Lemma~\ref{lem:H_f=f*G}. Now, we only have to show that~${\help_f}$ has an overt domain.
		
		For general~${f:\subseteq \nn \rightrightarrows \nn}$, there are two cases: If~${f}$ has an empty domain, then the same holds for~${\help_f}$ and we are done. Let~${\sigma \in \n^*}$ and~${x \in \dom(f)}$ be arbitrary, otherwise. Then, we define~${y \in \nn}$ to be an extension of~${\sigma}$ with the following properties: First,~${\pi_0(y)}$ is computable and all of its codes are greater than~${|\sigma|}$. Secondly,~${\pi_n(y) = x}$ holds for all~${n \geq |\sigma|}$. Since~${\sigma}$ was chosen arbitrarily and its extension~${y}$ lies in the domain of~${\help_f}$, we conclude that the canonical enumeration of~${\n^*}$ witnesses that~${\help_f}$ is overt.
	\end{proof}
	As a last preparation, we show that domains can be restricted to binary sequences. This will become important since, as in the previous section, we will be working with binary trees.
	\begin{lemma}\label{lem:domain_2n_overt}
		For any problem~${f:\subseteq \nn \rightrightarrows \nn}$, there is a problem~${g:\subseteq 2^\n \rightrightarrows \nn}$ with~${f \weiheq g}$. Moreover, if~${f}$ has an overt domain, then~${g}$ can be chosen to have an overt domain, as well.
	\end{lemma}
	\begin{proof}
		Consider the function~${h\colon \nn \to 2^\n}$ defined by
		\begin{equation*}
			h(\langle n \rangle * x) := 0^n * \langle 1 \rangle * h(x)
		\end{equation*}
		for any~${n \in \n}$ and~${x \in \nn}$, where~${0^n \in 2^*}$ denotes the unique sequence of length~${n}$ that only consists of zeros. It is easy to see that there exists a computable function~${h^{-1}:\subseteq 2^\n \to \nn}$, defined on precisely those sequences in~${2^\n}$ with infinitely many~${1}$s, that is an inverse to~${h}$ in the following sense: Both~${h^{-1} \circ h}$ and~${h \circ h^{-1}}$ are the identity, respectively, on~${\nn}$ and~${\dom(h^{-1})}$. If we define~${g:\subseteq 2^\n \rightrightarrows \nn}$ with~${g := f \circ h^{-1}}$, we derive the claimed equivalence as follows:
		\begin{equation*}
			g = f \circ h^{-1} \weihleq f = f \circ h^{-1} \circ h \weihleq f \circ h^{-1} = g\period
		\end{equation*}
		Now, let us additionally assume that the domain of~${f}$ is overt. Consider the function~${\bar{h}\colon \n^* \to 2^*}$ defined by
		\begin{equation*}
			\bar{h}(\langle\rangle) := \langle\rangle \quad \text{and} \quad \bar{h}(\langle n \rangle * \tau) := 0^n *  \langle 1 \rangle * \bar{h}(\tau)
		\end{equation*}
		for any~${n \in \n}$ and~${\tau \in \n^*}$, where~${0^n \in 2^*}$ denotes (just like above) the unique sequence of length~${n}$ that only consists of zeros. Now, for any~${\tau \in \n^*}$ that is enumerated in~${(\pre \circ \dom)(f)}$, we enumerate~${\bar{h}(\tau)}$ and all of its initial segments. We show that this yields an enumeration of~${(\pre \circ \dom)(g)}$:
		
		Let~${x \in \dom(g)}$. Then,~${h^{-1}(x) \in \dom(f)}$ must hold. Consider an arbitrary prefix~${\sigma \in 2^*}$ of~${x}$. Then, there is a prefix~${\tau \in \n^*}$ of~${h^{-1}(x)}$ such that~${\bar{h}(\tau)}$ extends~${\sigma}$. Hence,~${\sigma}$ is part of our enumeration. Conversely, let~${\sigma \in 2^*}$ be part of our enumeration. Then, there must be a prefix~${\tau \in \n^*}$ of some~${x \in \dom(f)}$ such that~${\bar{h}(\tau)}$ extends~${\sigma}$. We conclude that~${\sigma}$ is a prefix of~${h(x) \in \dom(g)}$.
	\end{proof}
	The rest of this section is concerned with proving the following crucial result:
	\begin{proposition}\label{prop}
		Let~${f:\subseteq 2^\n \rightrightarrows\nn}$ and~${g:\subseteq \nn \rightrightarrows \nn}$ be problems satisfying the reduction~${\help_f \weihleq \help_g}$. If~${f}$ has an overt domain, then~${f \weihleq g}$ holds.
	\end{proposition}
	However, before we prove this statement, let us first continue with our intended applications:
	\begin{theorem}\label{thm:3}
		Let~${f, g:\subseteq \nn \rightrightarrows \nn}$ be problems with
		\begin{align*}
			f * \goedel &\weihleq g * \goedel\period
		\shortintertext{If~${f}$ has an overt domain, then}
			f &\weihleq g
		\end{align*}
		holds.
	\end{theorem}
	There is an interesting similarity to the Kreisel–Lacombe–Shoenfield–Tseitin theorem (see e.g.~\cite[Section~3.6]{Weihrauch}), as noted by Vasco Brattka. Similar to how we eliminate an appearance of~${\goedel}$ on the right hand side here, the mentioned theorem removes~${\varphi}$ (i.e.~the left inverse of~${\goedel}$) on the right hand side of an equality there. Moreover,~${(\pre \circ \dom)(f)}$ has to be computably enumerable here, while a dense subset of~${\dom(f \circ \varphi)}$ has to be computably enumerable there.
	
	He also noted the striking resemblance to \cite[Theorem~2.4]{LeRouxPauly}, where~${f \weihleq g * \cn}$ implies~${f \weihleq g}$ for so-called \emph{closed fractals}~${f}$. Recall that~${\goedel}$ was even equivalent to~${\cn}$ with respect to the \emph{continuous} Weihrauch degrees, which makes the resemblance particularly striking. However, Theorem~\ref{thm:3} does \emph{neither} transfer to~${\cn}$ \emph{nor} the continuous degrees as any such result would entail the contradiction~${\id \weiheq \cn}$.
	Before we return to the proof of Theorem~\ref{thm:3}, let us note the obvious question regarding the domains it requires:
	\begin{question}\label{quest}
		Does Theorem~\ref{thm:3} also hold \emph{without} the restriction to overt domains?
	\end{question}
	\begin{proof}[Theorem~\ref{thm:3}]
		Assume that~${f * \goedel \weihleq g * \goedel}$ holds. If~${f}$ has an overt domain, then by Lemma~\ref{lem:domain_2n_overt}, there is~${f':\subseteq 2^\n \rightrightarrows \nn}$ with an overt domain satisfying~${f \weiheq f'}$. By Lemma~\ref{lem:H_f=f*G}, we have~${\help_{f'} \weiheq f' * \goedel \weiheq f * \goedel}$ and~${\help_g \weiheq g * \goedel}$. We apply Proposition~\ref{prop} and conclude~${f \weiheq f' \weihleq g}$.
	\end{proof}
	With this, our main result follows without any effort:
	\begin{proof}[Theorem~\ref{thm:2}]
		In the proof of Theorem~\ref{thm:1}, we have already seen that the reduction~${\goedel^{[n]} \weihleq \goedel^{[n+1]}}$ holds. In order to derive the strict reduction, assume that~${n \in \n}$ is minimal with~${\goedel^{[n+1]} \weihleq \goedel^{[n]}}$. From Theorem~\ref{thm:1}, we know that~${n}$ must be positive.\footnote{This can also be seen directly using a simple continuity argument.} By Corollary~\ref{lem:G^n_overt_domain}, the domain of (some problem of degree)~${\goedel^{[n]}}$ is overt. Hence, Theorem~\ref{thm:3} yields~${\goedel^{[n]} \weihleq \goedel^{[n-1]}}$, which contradicts the minimality of~${n}$.
	\end{proof}
	
	In order to derive the last missing piece, i.e.~Proposition~\ref{prop}, let us fix two problems~${f:\subseteq 2^\n \rightrightarrows \nn}$ and~${g:\subseteq \nn \rightrightarrows \nn}$ such that~${f}$ has a non-empty and overt domain. (The claim is trivial if~${f}$ has an empty domain.)
	Similar to the previous section, we also fix two computable functions~${h:\subseteq \nn \to \nn}$ and~${k:\subseteq \nn \to \nn}$. Let~${e \in \n}$ be some code of~${\pi_0 \circ k}$. We investigate the following statement:
	\begin{equation*}\tag{$\dagger$}
		\help_f \weihleq \help_g \quad \text{is realized by~${h}$ (for solutions) and~${k}$ (for instances)}
	\end{equation*}
	Since we are now considering~${\help_f}$ instead of~${\help}$, our notion of being nice changes:
	\begin{definition}\label{def:nice_new}
		A finite sequence~${\sigma \in \n^*}$ is nice if and only if~${(\zeta \circ \pi_n)(\sigma)}$ is prefix of an element in~${\dom(f)}$, for every~${n > 0}$.
	\end{definition}
	In the previous section, any computable sequence of increasingly good comparable nice approximations led to an element in~${\dom(\help)}$ and, conversely, any element of~${(\pre \circ \dom)(\help)}$ was nice. In general, both properties are no longer satisfied: Depending on the domain of~${f}$, a sequence in~${(\pre \circ \dom)(f)}$ as mentioned does not necessarily yield an inhabitant of~${\dom(f)}$ in its limit. (Think of a domain consisting of precisely those sequences in~${2^\n}$ with only finitely many~${1}$s. Then, a sequence of prefixes might yield an object with infinitely many~${1}$s.) We will handle this problem manually later using choice on Baire space.
	
	Regarding the second property, our notion of \emph{nice} is an over-approximation: For~${x \in \dom(\help_f)}$, we are only guaranteed sensible data for~${(\zeta \circ \pi_{e+1})(x)}$ if~${e \in \n}$ is code of~${\pi_0(x)}$. If~${e}$ is not such a code, then~${\pi_{e+1}(x)}$ might just be any number sequence. In particular, it is possible that~${x}$ has prefixes that are not nice in the sense of Definition~\ref{def:nice_new}. It will turn out that this fact has no effect on our proof.
	We also update our splitting property:
	\begin{definition}\label{def:splitting_advanced}
		A code~${e \in \n}$ satisfies the splitting property if and only if for any nice~${\sigma \in \n^*}$, there are~${\tau_0, \tau_1 \in \n^*}$ satisfying the following:
		\begin{itemize}
			\item~${\tau_0}$ and~${\tau_1}$ are nice extensions of~${\sigma}$,
			\item~${\pi_0(\tau_0) = \pi_0(\tau_1)}$,
			\item~${(\zeta \circ \pi_n)(\tau_0) = (\zeta \circ \pi_n)(\tau_1) = (\zeta \circ \pi_n)(\sigma)}$ for all~${n \in \n}$ with~${0 < n \leq |\sigma|}$,
			\item~${\varphi^{\tau_0}_e}$ and~${\varphi^{\tau_1}_e}$ are incomparable.
		\end{itemize}
	\end{definition}
	The reason for our newly added condition is precisely the property that sequences in~${(\pre \circ \dom)(\help_f)}$ as mentioned do not necessarily converge to an inhabitant of~${\dom(\help_f)}$. As soon as an initial segment~${(\zeta \circ \pi_n)(\sigma)}$ for~${n > 0}$ has been visited and initially defined (in the sense that it has positive length), it should never be touched again by our effective search. Instead, in a second pass after having constructed our tree as before, we will manually extend these prefixes in a way that is guaranteed to produce elements in~${\dom(\help_f)}$ in their limit.
	\begin{lemma}\label{lem:e_dagger_splitting_no}
		If~${e}$ violates the splitting property, then ($\dagger$) implies~${f \weihleq g}$.
	\end{lemma}
	\begin{proof}
		If the splitting property fails, then there is a nice sequence~${\sigma \in \n^*}$ such that~${\varphi^{\tau_0}_e}$ and~${\varphi^{\tau_1}_e}$ are comparable for any two nice extensions~${\tau_0, \tau_1 \in \n^*}$ of~${\sigma}$ if~${\pi_0(\tau_0) = \pi_0(\tau_1)}$ and~${(\zeta \circ \pi_n)(\tau_0) = (\zeta \circ \pi_n)(\tau_1) = (\zeta \circ \pi_n)(\sigma)}$ are satisfied for all~${n \in \n}$ with~${0 < n \leq |\sigma|}$.
		
		Let~${(x_n)_{n \leq |\sigma|} \subseteq \nn}$ be a collection~${(|\sigma|+1)}$-many sequences with the following properties: First,~${x_0}$ is a computable extension of~${\pi_0(\sigma)}$ such that the smallest code of~${x_0}$ lies strictly above~${|\sigma|}$. Secondly, we define~${x_n := \pi_n(\sigma) * \bm{0}}$ for any other~${n \in \n}$ with~${0 < n \leq |\sigma|}$. For any such~${n}$, this entails~${\zeta(x_n) = (\zeta \circ \pi_n)(\sigma)}$.
		
		We define~${j\colon \dom(f) \to \dom(\help_f)}$ to be the computable function that maps any~${z \in \dom(f)}$ to the unique sequence~${j(z)}$ satisfying the following: First, the equality~${(\pi_n \circ j)(z) = x_n}$ holds for all~${n \leq |\sigma|}$. Secondly, we set~${(\pi_n \circ j)(z)}$ to be the canonical\footnote{By this, we mean the sequence that results from~${z}$ if each member is raised by~${1}$.} sequence with~${(\zeta \circ \pi_n \circ j)(z) = z}$ for all other~${n > |\sigma|}$. Notice that by definition of~${x_0}$ and~${j}$, the property~${(\zeta \circ \pi_{e+1} \circ j)(z) = z \in \dom(f)}$ is guaranteed for any~${z \in \dom(f)}$ and code~${e}$ of~${x_0}$. Hence, the range of~${j}$ lies within~${\dom(\help_f)}$ and, in particular, it lies in the domain of~${\pi_0 \circ k}$.
		
		Consider two~${z, w \in \dom(f)}$. We claim that~${\varphi^{\tau_0}_e}$ and~${\varphi^{\tau_1}_e}$ are comparable for any two prefixes~${\tau_0}$ and~${\tau_1}$ of~${f(z)}$ and~${f(w)}$, respectively, with~${|\tau_0| = |\tau_1|}$. The argument works like the matching part in the proof of Lemma~\ref{lem:e_splitting_no}. Regarding the new condition,~${(\zeta \circ \pi_n)(\tau_0) = (\zeta \circ \pi_n)(\tau_1) = (\zeta \circ \pi_n)(\sigma)}$ holds by construction of~${(x_n)_{n \leq |\sigma|}}$ for all positive~${n \leq |\sigma|}$ if~${|\tau_0|, |\tau_1| \geq |\sigma|}$. Hence, by our assumption,~${\varphi^{\tau_0}_e}$ and~${\varphi^{\tau_1}_e}$ are comparable.
		Recall that~${e}$ was a code of~${\pi_0 \circ k}$. Hence,~${(\pi_0 \circ k)(z) = (\pi_0 \circ k)(w)}$ holds. We conclude that~${\pi_0 \circ k}$ is constant on the set~${\dom(f)}$. Since it must be computable, let~${n \in \n}$ be such that this function~${\pi_0 \circ k}$ constantly maps to~${\varphi_n}$ on~${\dom(f)}$. Now, we describe how to extract witnesses for~${f \weihleq g}$ from the gathered information.
		
		Let~${z \in \dom(f)}$ be an arbitrary instance. From this, we construct an instance~${(k \circ j)(z)}$ of~${\help_g}$. We know that~${(\pi_0 \circ k \circ j)(z)}$ has code~${n}$. Hence, the result of~${(\zeta \circ \pi_{n+1} \circ k \circ j)(z)}$ is an instance of~${g}$. Let~${w}$ be a solution for this. Then,~${\langle \bm{n}, w \rangle}$ solves the instance~${(k \circ j)(z)}$ of~${\help_g}$. Hence,~${h(\langle j(z), \langle \bm{n}, w \rangle\rangle)}$ is a solution for~${j(z)}$ of~${\help_f}$. It is given by a pair consisting of a code~${m \in \n}$ for~${(\pi_0 \circ j)(z) = x_0}$ together with a solution for~${(\zeta \circ \pi_{m+1} \circ j)(z)}$, which is equal to~${z}$ since any code of~${x_0}$ must lie above~${|\sigma|}$. In conclusion, the maps
		\begin{equation*}
			{w \mapsto (\pi^r \circ h)(\langle j(z), \langle \bm{n}, w\rangle \rangle)} \ \text{(for solutions) and}\  {\zeta \circ \pi_{n+1} \circ k \circ j} \ \text{(for instances)}
		\end{equation*}
		witness the reduction~${f \weihleq g}$.
	\end{proof}
	\begin{lemma}\label{lem:e_dagger_splitting_yes}
		If~${e}$ satisfies the splitting property, then ($\dagger$) cannot hold.
	\end{lemma}
	\begin{proof}
		We define a map~${T:\subseteq 2^* \to \n^*}$ using finite approximations~${(T_n)_{n \in \n}}$ of the same signature. For each~${n \in \n}$, the function~${T_n}$ is supposed to satisfy the following invariants:~${T_n(\tau)}$ properly extends~${T_n(\sigma)}$ for any proper extension~${\tau \in \dom(T_n)}$ of~${\sigma \in \dom(T_n)}$. The range of~${T_n}$ only consists of nice sequences. The range of~${\pi_0 \circ T_n}$ only consists of pairwise comparable sequences. The domain of~${T_n}$ is finite. Whenever~${T_n}$ is defined on one of~${\sigma * \langle 0 \rangle}$ or~${\sigma * \langle 1 \rangle}$, for~${\sigma \in \dom(T_n)}$ with~${|\sigma|}$ even, then it must be defined on both. Also,~${\varphi^{T_n(\sigma * \langle 0 \rangle)}_e}$ and~${\varphi^{T_n(\sigma * \langle 1 \rangle)}_e}$ must be incomparable in this case.
		
		Now, we begin our construction:~${T_0}$ is only defined on the empty sequence, which it maps to itself. Assume that~${T_n}$ has already been defined (and that it satisfies our invariants). Let~${\sigma \in 2^*}$ be the~${n}$-th sequence in a computable enumeration of~${2^*}$ that visits each element infinitely often. Assume that~${\sigma \in \dom(T_n)}$ holds. Let~${\rho \in \n^*}$ be a nice extension of~${T_n(\sigma)}$ such that~${\pi_0(\rho)}$ extends each element in the range of~${\pi_0 \circ T_n}$ and~${(\zeta \circ \pi_k)(\sigma) = (\zeta \circ \pi_k)(\rho)}$ holds for all~${k > 0}$. Regarding the former, notice that the range of~${\pi_0 \circ T_n}$ only consists of pairwise comparable elements by our invariant.
		
		There are two cases to distinguish: Assume that~${|\sigma|}$ is even. If both~${\sigma * \langle 0 \rangle}$ and~${\sigma * \langle 1 \rangle}$ are missing in~${\dom(T_n)}$, then let~${\tau_0, \tau_1 \in \n^*}$ be two nice extensions of~${\rho}$ such that both~${\varphi^{\tau_0}}$ and~${\varphi^{\tau_1}}$ are incomparable, and the following are satisfied:~${\pi_0(\tau_0) = \pi_0(\tau_1)}$ as well as~${(\zeta \circ \pi_k)(\tau_0) = (\zeta \circ \pi_k)(\tau_1) = (\zeta \circ \pi_k)(\rho)}$ holds for all~${k \in \n}$ with~${0 < k \leq |\rho|}$. Finally, set~${T_{n+1} := T_n \cup \{(\sigma * \langle 0 \rangle, \tau_0), (\sigma * \langle 1 \rangle, \tau_1)\}}$. Clearly,~${T_{n+1}}$ still satisfies all of our invariants. Notice that~${\tau_0}$ and~${\tau_1}$ can be searched for effectively as we have a computable enumeration of~${(\pre \circ \dom)(f)}$.
		
		Otherwise, assume~${|\sigma|}$ is odd. Then, there are~${i, j \in \n}$ with~${2\langle i, j \rangle + 1 = |\sigma|}$. If~${i}$ is positive, we do the following for each~${b \in 2}$ satisfying~${\sigma * \langle b \rangle \notin \dom(T_n)}$: If~${(\zeta \circ \pi_i)(\rho) * \langle b \rangle}$ is among the first~${n}$-many sequences of our computable enumeration of~${(\pre \circ \dom)(f)}$, then let~${\tau_b \in \n^*}$ be an extension of~${\rho}$ satisfying the equality~${(\zeta \circ \pi_i)(\tau_b) = (\zeta \circ \pi_i)(\rho) * \langle b \rangle}$ and~${(\zeta \circ \pi_k)(\tau_b) = (\zeta \circ \pi_k)(\rho)}$ for all~${k \neq i}$. Finally,~${T_{n+1}}$ results from~${T_n}$ by adding~${(\sigma * \langle 0 \rangle, \tau_0)}$ or~${(\sigma * \langle 1 \rangle, \tau_1)}$, depending on whichever has just been defined. Regarding the case, in which we add both, notice that~${\pi_0(\tau_b)}$ only extends~${\pi_0(\rho)}$ with zeros, for~${b \in 2}$. Hence, they are comparable and all of our invariants stays intact.
		
		After each~${T_n}$ has been defined, we set~${T := \bigcup_{n \in \n} T_n}$. Notice that the graph of~${T}$ is computably enumerable since each step of our construction was effective. Also,~${T}$ satisfies all of our invariants except for the property of having a finite domain, of course. However, there are some key differences to our construction in the proof of Lemma~\ref{lem:e_splitting_yes}: It is no longer guaranteed that~${T}$ is total, which also does not allow us to extend it to a total function~${\bar{T}}$ on~${2^\n}$. Moreover, it is possible that~${T}$ maps to objects outside of~${\dom(\help_f)}$.
		
		Our final task is to find~${x \in 2^\n}$ such that~${T(\restr{x}{n})}$ is defined for all~${n \in \n}$ and yields an element~${y := \lim_{n \in \n} T(\restr{x}{n})}$ in~${\dom(\help_f)}$ but for which~${(\pi_0 \circ k)(y)}$ is non-computable. Beginning with~${\sigma := \langle \rangle \in \dom(T)}$, assume that we have already defined a prefix~${\sigma \in \dom(T)}$ of~${x}$. Similar to the construction of~${T}$, there are two cases to consider: If~${|\sigma|}$ is even, let~${n \in \n}$ be such that~${2n = |\sigma|}$ holds. If~${\varphi_n}$ is total, choose~${b \in 2}$ such that~${\varphi^{T(\sigma * \langle b \rangle)}_e}$ is \emph{not} a prefix of~${\varphi_n}$ (if interpreted as a sequence). If~${\varphi_n}$ is not total, the choice of~${b}$ does not matter. Then, continue the construction with~${\sigma := \sigma * \langle b \rangle}$. By definition of~${T}$ it is clear that this new~${\sigma}$ also lies in~${\dom(T)}$. Notice that in the end, this part of the construction will ensure that~${\varphi^y_e = (\pi_0 \circ k)(y)}$ is non-computable.
		
		Otherwise, if~${|\sigma|}$ is odd, let~${i, j \in \n}$ be such that~${2\langle i, j \rangle + 1 = |\sigma|}$ holds. If~${i}$ is positive, consider the sequence~${\tau := (\zeta \circ \pi_i \circ T)(\sigma)}$. By construction of~${T}$, it is guaranteed that this sequence lies in~${(\pre \circ \dom)(f)}$. Let~${z \in \dom(f)}$ be minimal (with respect to a well-order on~${\dom(f)}$) infinite extension of~${\tau}$. Then, set~${\sigma := \sigma * \langle z_{|\tau|} \rangle}$, i.e.~we extend~${\sigma}$ such that~${(\zeta \circ \pi_i \circ T)(\sigma) = \restr{z}{(|\tau| + 1)}}$ becomes a proper extension of~${\tau}$ that is still an initial segment of~${z}$. By definition of~${T}$, it is clear that this new~${\sigma}$ also lies in~${\dom(T)}$.
		
		While this part of the argument was highly non-computable, it is important that our \emph{previous step}, the construction of~${T}$ itself, was computably enumerable. Only because of this property is it now guaranteed that~${\pi_0(y)}$ is a computable sequence. This follows since~${\pi_0(y)}$ is comparable to each sequence in the range of~${\pi_0 \circ T}$ by our invariant.
		
		Let~${n > 0}$ be arbitrary. We claim that~${(\zeta \circ \pi_n)(y) \in \dom(f)}$ holds: For this, let~${z \in \dom(f)}$ be the minimal infinite extension of~${(\zeta \circ \pi_n \circ T)(\restr{x}{n})}$. We claim that~${(\zeta \circ \pi_n)(y) = z}$ holds. Let~${k \geq n}$ be arbitrary and assume~${(\zeta \circ \pi_n \circ T)(\restr{x}{k})}$ was a prefix of~${z}$. If~${k}$ is even, then~${(\zeta \circ \pi_n \circ T)(\restr{x}{k}) = (\zeta \circ \pi_n \circ T)(\restr{x}{(k+1)})}$ follows from the fact that $T(\restr{x}{(k+1)})$ is part of an extension of $T(\restr{x}{k})$ in the sense of Definition~\ref{def:splitting_advanced} and that~${T(\restr{x}{k})}$ has length above~${k \geq n}$. Otherwise, if~${k}$ is odd, let~${i, j \in \n}$ be such that~${2\langle i, j \rangle + 1 = k}$ holds. If~${i}$ is distinct from~${n}$, we have~${(\zeta \circ \pi_n \circ T)(\restr{x}{k}) = (\zeta \circ \pi_n \circ T)(\restr{x}{(k+1)})}$ by construction. If~${i = n}$ holds, then~${z \in \dom(f)}$ is the minimal infinite extension of~${(\zeta \circ \pi_n \circ T)(\restr{x}{k})}$ (any smaller infinite extension would also have been a smaller infinite extension of~${(\zeta \circ \pi_n \circ T)(\restr{x}{n})}$). Hence,~${(\zeta \circ \pi_n \circ T)(\restr{x}{(k+1)})}$ must be a prefix of~${z}$. In fact, by construction, it is a \emph{proper} prefix. Notice also that this case with~${i = n}$ is visited infinitely often. Hence,~${(\zeta \circ \pi_n)(y)}$ is not just a finite prefix in~${(\pre \circ \dom)(f)}$ but even an infinite sequence in~${\dom(f)}$.		
		
		We conclude~${y \in \dom(\help_f)}$ and, hence,~${k(y) \in \dom(\help_g)}$. However,~${(\pi_0 \circ k)(y)}$ is non-computable. This contradicts the definition of~${\dom(\help_g)}$.
	\end{proof}
	Combining the last two lemmas, we complete the proof of our proposition:
	\begin{proof}[Proposition~\ref{prop}]
		Assume that the reduction~${\help_f \weihleq \help_g}$ holds and is realized by~${h:\subseteq \nn \to \nn}$ for solutions and~${k:\subseteq \nn \to \nn}$ for instances. Since our claim is trivial if~${f}$ has an empty domain, we furthermore assume that~${f}$ has a non-empty and overt domain.
		
		If~${e \in \n}$ is a code of~${\pi_0 \circ k}$ and violates the splitting property, then by Lemma~\ref{lem:e_dagger_splitting_no}, our reduction implies~${f \weihleq g}$. Otherwise, if~${e}$ satisfies the splitting property, we arrive at a contradiction by Lemma~\ref{lem:e_dagger_splitting_yes}.
	\end{proof}
	
	\subsubsection*{\ackname}
	I would like to thank Vasco Brattka for bringing this question to my attention and for our many discussions on the topic. I would also like to thank the organizers of the CCA 2025 conference in Kyoto and the seminar of the Swansea theoretical computer science group for their kind invitations, which allowed me to present first results in the early stages of this project.
	
	\bibliographystyle{splncs04}
	\bibliography{goedel}

\begin{thebibliography}{1}
\providecommand{\url}[1]{\texttt{#1}}
\providecommand{\urlprefix}{URL }
\providecommand{\doi}[1]{https://doi.org/#1}

\bibitem{BrattkaGoedel}
Brattka, V.: On the complexity of computing {G}\"odel numbers (2023).
  \doi{10.48550/arXiv.2302.04213}, preprint: arXiv:2302.04213

\bibitem{BG11}
Brattka, V., Gherardi, G.: Weihrauch degrees, omniscience principles and weak
  computability. The Journal of Symbolic Logic  \textbf{76}(1),  143--176
  (2011). \doi{10.2178/jsl/1294170993}

\bibitem{BGM12}
Brattka, V., Gherardi, G., Marcone, A.: The {B}olzano-{W}eierstrass theorem is
  the jump of weak {K}{\H o}nig's lemma. Annals of Pure and Applied Logic
  \textbf{163}(6),  623--655 (2012). \doi{10.1016/j.apal.2011.10.006}

\bibitem{BGP}
Brattka, V., Gherardi, G., Pauly, A.: Weihrauch complexity in computable
  analysis. In: Handbook of computability and complexity in analysis, pp.
  367--417. Theory and Applications of Computability, Springer, Cham (2021).
  \doi{10.1007/978-3-030-59234-9_11}

\bibitem{BP18}
Brattka, V., Pauly, A.: On the algebraic structure of {W}eihrauch degrees.
  Logical Methods in Computer Science  \textbf{14}(4),  Paper No. 4, 36 (2018).
  \doi{10.1080/10724117.2007.11974704}

\bibitem{LeRouxPauly}
Le~Roux, S., Pauly, A.: Finite choice, convex choice and finding roots. Logical
  Methods in Computer Science  \textbf{11}(4),  4:6, 30 (2015).
  \doi{10.2168/LMCS-11(4:6)2015}

\bibitem{PaulyOvert}
Pauly, A.: On the topological aspects of the theory of represented spaces.
  Computability  \textbf{5}(2),  159--180 (2016). \doi{10.3233/COM-150049}

\bibitem{Spector}
Spector, C.: On degrees of recursive unsolvability. Annals of Mathematics.
  Second Series  \textbf{64},  581--592 (1956). \doi{10.2307/1969604}

\bibitem{Weihrauch}
Weihrauch, K.: Computability, EATCS Monographs on Theoretical Computer Science,
  vol.~9. Springer-Verlag, Berlin (1987). \doi{10.1007/978-3-642-69965-8}

\end{thebibliography}
	
\end{document}